\documentclass[11pt,letterpaper,oneside]{article}
\usepackage[letterpaper,hmargin=1.06in,top=1.06in,bottom=1.08in,includefoot,footskip=23pt]{geometry}
\usepackage[T1]{fontenc}
\usepackage{lmodern,amsmath,amssymb,amsthm,microtype}
\microtypesetup{protrusion=false}

\usepackage[hidelinks]{hyperref}
\usepackage{orcidlink}
\newcommand{\papertitle}{Equal Unions with Prescribed Group Sizes}
\hypersetup{pdftitle={\papertitle},pdfauthor={Chunran Zhang},
  pdfsubject={Extremal set theory and superimposed codes}}
\newcommand{\ceil}[1]{\left\lceil #1\right\rceil}
\newcommand{\floor}[1]{\left\lfloor #1\right\rfloor}
\newtheorem{theorem}{Theorem}
\newtheorem*{searchlemma}{Search lemma}
\newtheorem*{replaylemma}{Replay lemma}
\newtheorem*{populationlemma}{Population lemma}
\newtheorem{corollary}[theorem]{Corollary}
\newcommand{\ord}{\asymp}
\begin{document}
\begin{center}
{\LARGE\bfseries\papertitle\par}
\vspace{1.2em}
{\large Chunran Zhang\,\orcidlink{0009-0005-8865-2090}\par}
\vspace{.3em}
School of Computing and Artificial Intelligence\\
Southwest Jiaotong University\\
\href{mailto:chronis@my.swjtu.edu.cn}{\texttt{chronis@my.swjtu.edu.cn}}
\end{center}
\begin{abstract}
Fix $m\ge2$ positive integers with sum $k$ and minimum $u$.
How small can the ground set of $n$ labelled sets be if no $m$
pairwise disjoint groups of these sizes have the same union?
For $n\ge2k$ the answer is $\Theta(u\log(n/k))$.
Thus merging all but a smallest group into one changes the answer
by at most an absolute factor. We determine the order for all $n\ge k$
and the exact value $\lceil(n-k+1)/(m-1)\rceil$ when $n-k<(m-1)(u+1)$.

For the lower bound we search for a hidden set of labels.
Each positive answer deletes the queried label and reveals the new union.
To replay the search we record the survivors, the labels whose deletion
changed the union, and the positions of the \emph{other} positive answers.

We obtain rate $\Theta(1/r)$ for disjointly $r$-superimposed codes
and for $r$-locally thin families of either parity. On a channel
supporting $d$ simultaneous transmissions, the minimum length of a
fixed schedule clearing up to $k$ of $n$ stations is
$\Theta((k/d)(1+\log(n/k)))$ for $1\le d<k\le n$.
\end{abstract}
\section{Introduction}

Write $[q]=\{1,\ldots,q\}$. Let $F_1,\ldots,F_n$ be subsets of $[q]$, with repetitions allowed.
For a group $A\subseteq[n]$ of labels, write $U(A)=\bigcup_{x\in A}F_x$.
A \emph{collision} consists of pairwise disjoint groups $A_1,\ldots,A_m$ with
\[
                         U(A_1)=\cdots=U(A_m).
\]
How large must $q$ be to avoid a collision with prescribed group sizes?

Without the size constraint, Lindstr\"om~\cite[Theorem~A]{lindstrom}
showed that more than $(m-1)q$ nonempty sets force a collision
of $m$ nonempty groups. Taking $m-1$ copies of each singleton
gives equality. In Sober\'on's colourful version~\cite[Proposition~5.5.3]{soberon}
each chosen colour contributes one label to each group. The groups
thus have equal size, but the number of chosen colours is free.
Here we prescribe each size in advance.

Let $Q(n;u_1,\ldots,u_m)$ be the least $q$ for which one can choose
$F_1,\ldots,F_n\subseteq[q]$ avoiding every collision with $|A_j|=u_j$
for all $j$. Put $L(n,k)=1+\floor{\log(n/k)}$. All logarithms are binary.

\begin{theorem}\label{thm:balanced-disjoint}
Let $m\ge2$, $1\le u=u_1\le\cdots\le u_m$ and $k=\sum_j u_j\le n$.
Then
\[
 Q(n;u_1,\ldots,u_m)\ord \min\{D,\,uL(n,k)\},
 \qquad D=\ceil{\frac{n-k+1}{m-1}},
\]
where the comparison constants are absolute. If $D\le u+1$, then
$Q(n;u_1,\ldots,u_m)=D$.
\end{theorem}

Merging $A_2,\ldots,A_m$ gives a collision of sizes $u,k-u$.
The converse can fail. Yet $mu\le k$ gives $D\ge u(n/k-1)$,
so for $n\ge2k$ Theorem~\ref{thm:balanced-disjoint} yields
\[
 Q(n;u_1,\ldots,u_m)\ \ord\ Q(n;u,k-u)\ \ord\ u\log(n/k).
\]
When $n=k$, a single point suffices. If only $F_1$ contains it,
exactly one group has nonempty union.

\newpage
\subsection{What a deletion tells us}

View the sets as the columns of their $q\times n$ incidence matrix.
Row $i$ \emph{hits} label $x$ if $i\in F_x$. It hits a group if
it hits at least one of its labels. Thus $U(A)$ is the set of rows hitting $A$.

For the upper bound we may merge the last $m-1$ groups.
Assign the labels independently and uniformly to $4u$ buckets,
one row per bucket. Fix $k$ labels and designate $u$ of them as
the first group. A collision forces the other $k-u$ labels into
the buckets occupied by this group, an event of probability at most
$4^{-(k-u)}\le2^{-k}$.

For the lower bound we must find all $m$ groups.
Consider $n>2k$ and $u\ge4$.
Suppose there is no collision. The hidden target $S$ consists of
$t=\floor{u/2}$ labels. We see its union and may ask whether a label
is still present. Each positive answer deletes that label and reveals
the new union. For any family of targets there is a deterministic
search that finds $a=\floor{t/2}$ labels in $O(k(q/t)^2)$ questions
on at least half the targets. When no label is likely to remain, the absence of a collision
lets us choose a label to discard. The key is to bound the total
number of such discards.

What must we record to replay the search? Let $B$ be the set of
survivors. For each row that disappears, mark the last label hitting
it. Call this label its \emph{last witness}. Write $Z$ for the set
of marked labels. At any time, if $P$ is the set of labels deleted
so far, the current union is
\[
                       U(B)\cup U(Z\setminus P).
\]
Indeed, each row that ever appears either hits $B$ or stays present
until we delete its last witness. We need neither the order of the
marks nor the rows they witness.

Each mark also determines an answer. The first query about a marked
label succeeds. For $a$ deletions in at most $J$ questions, we record
$Z$ and the positions of the remaining $a-z$ positive answers, where
$z=|Z|$. For fixed $B$ and $z$ this gives at most
\[
                       \binom nz\binom J{a-z}
\]
descriptions. The lower indices add to $a$. Since $2a\le k$, we can
bound $\binom nz$ by $(2n/k)^z\binom kz$ and sum
$\binom kz\binom J{a-z}$ over $z$ to get $\binom{k+J}a$.

To control $(2n/k)^z$ we replace some witnesses by initial hit counts.
The search determines who survives. We choose a population in which
at least half the targets need only $O(q)$ extra bits for counts and
witnesses, for \emph{every} surviving half. Searching this family gives
short descriptions for at least a quarter of all targets in the population.

\subsection{Consequences}

A slot succeeds if between $1$ and $d$ active stations transmit.
Split $k$ stations as evenly as possible into $d+1$ groups. In a
collision each row hits either none or at least $d+1$ of the stations.
If just these stations are active, no slot succeeds.
For $n\ge2k$ this gives the $\Omega((k/d)L(n,k))$ lower bound for
fixed schedules, closing the $\log(k/d)$ gap in De~Bonis~\cite[Section~5]{debonis}.

For disjointly $r$-superimposed codes, two groups of size $r$ give the missing
$O(1/r)$ upper bound on the rate~\cite[Problem~5.3]{csuros}.
For $r$-locally thin families, sizes $\floor{r/2},\ceil{r/2}$
give the same bound for both parities.
Section~\ref{sec:applications} gives matching constructions.

For Lean~4 proofs of Theorem~\ref{thm:balanced-disjoint} and
Corollaries~\ref{cor:thin}--\ref{cor:rates}, see
\href{https://github.com/ln-one/equal-unions}{\texttt{github.com/ln-one/equal-unions}}.

\newpage
\section{Proof of Theorem~\ref{thm:balanced-disjoint}}\label{sec:code}

\subsection{Two constructions}

Identify each row with the labels it hits. Partition $n-k+1$
labels into $D$ rows of size at most $m-1$. Every $k$-set meets
some row, and no row can hit all $m$ groups.

For a second construction assign each label independently and uniformly
to one of $4u$ buckets, one row per bucket. Fix a $k$-set $A$ and
a $u$-subset $A_1$. For a collision on $A$ with first group $A_1$,
every label of $A\setminus A_1$ must fall in a bucket occupied by $A_1$.
Conditioned on the assignments of $A_1$, this has probability at most
$4^{-(k-u)}\le2^{-k}$.
For $\ell$ independent assignments the probability of any collision
is therefore at most
\[
            \binom nk\binom ku 2^{-k\ell}
            \le \big(2en/(k\,2^\ell)\big)^k .
\]
Taking $\ell=\ceil{\log(4en/k)}$ gives $4u\ell=O(uL(n,k))$ rows.

\subsection{Disjoint covers and the exact range}

Given a pool $X$ of labels, call the rows in $U(X)$ \emph{active}.
A \emph{cover} of $X$ is a set $C\subseteq X$ with $U(C)=U(X)$.
If $|X|\ge k$, then $m$ disjoint covers of size at most $u$ yield a
collision. Pad each cover to the prescribed size with unused labels
from $X$. Its union cannot grow.

\paragraph{The discard rule.}
Fix $h\ge2$. Whenever the pool lacks $h$ disjoint covers, we can
discard a label. If initially $w$ rows are active, at most $(h-1)w$
such discards occur, even with arbitrary intervening deletions.

Choose disjoint groups $C_1,\ldots,C_h\subseteq X$ with a common
union $W$ maximal under inclusion. Empty groups are allowed.
Since $W\ne U(X)$, choose $x\in X$ with $F_x\not\subseteq W$.

No collection of $h$ disjoint groups in $X$ with equal union can use $x$.
Indeed, suppose $B_1,\ldots,B_h$ were such groups with $x\in B_1$.
Adjoin to each $C_j$ all $y\in B_j$ with $F_y\not\subseteq W$.
None of these labels occurs in any $C_i$. The enlarged groups are
still disjoint and all have union $W\cup U(B_1)$, strictly larger
than $W$.

Discard $x$. Every discarded label carries a nonempty set.
If the discarded labels contained $h$ disjoint nonempty groups of
equal union, all these groups were present when the first of their
labels was discarded. This contradicts the claim. Lindstr\"om's
theorem now bounds the number of discards by $(h-1)w$.

\paragraph{The dense range.}
Apply the rule with $h=m$ until $m$ disjoint covers remain.
If $q<D$, the pool still contains at least $n-(m-1)q\ge k$ labels.
In each cover keep one witness per active row, that is, one label
hit by that row. The trimmed covers have size at most $q$.
If also $q\le u$, padding gives a collision.
Thus avoiding collisions requires $q\ge\min(D,u+1)$. This proves
the exact claim and suffices for $n\le2k$, since then $L(n,k)\le2$.

Henceforth $n>2k$ and there is no collision. Since $k\ge mu$,
we have $D>u$, so $q>u$. Further, each column occurs at most $k-1$
times, giving $q\ge\log(n/(k-1))$. This settles $u<4$. For larger
$u$ we must gain a factor of order $u$ over this last estimate.

\newpage
\subsection{Finding half the labels}

Let $u\ge4$ and put
\[
 t=\floor{u/2},\quad a=\floor{t/2},\quad b=t-a,\quad
 h=\ceil{32kq/t^2},\quad J=2h(a+q).
\]
Fix the matrix and a nonempty family of possible targets $S$, each of size $t$.
At every step we see the union of the remaining target $T$, initially
$S$. We may ask if $x\in T$. If so we delete $x$ from $T$.

\begin{searchlemma}
For any such family there is a deterministic search that finds $a$
labels in at most $J$ questions on at least half its members.
\end{searchlemma}
\begin{proof}
Choose $S$ uniformly from the family. Condition throughout on the
unions and answers seen so far.
Let the pool consist of all unqueried labels $x$ with $F_x\subseteq U(T)$. Then $T$ is a cover of the pool, and the pool
can only shrink. Stop at the $a$th deletion.
Break ties by a fixed order.
If some label has conditional probability greater than $1/h$ of
belonging to $T$, ask about it. Otherwise ask about a label given
by the discard rule with parameter $h$.

\paragraph{Repairing the covers.}
We must show that in the latter case the discard rule applies. Suppose
instead that the pool contains $h$ disjoint covers. Since $|T|\ge t/2$
and the marginal probabilities sum to $|T|$, the bound $1/h$ on each
forces at least $ht/2\ge k$ labels in the pool. The covers we have need not be small. The conditional copies
of $T$ are small but may overlap. We use the former to
repair the latter.

Draw $2m$ independent copies of $T$ from its conditional distribution.
For each active row, its witness in a copy is the least label it hits there.
Arrange the $h$ covers on a circle. Since $h\ge2m$, we can reserve
$2m$ consecutive covers, choosing the starting point uniformly
and independently of the copies. Erase from the copies every label
in a reserved cover or in more than one copy.

Condition on one copy. Fix an active row and let $x$ be its witness
in this copy. Each other copy contains $x$ with probability at most
$1/h$. At most one cover contains $x$, and each cover is reserved
with probability $2m/h$. Thus $x$ is erased with probability at most
$(2m-1)/h+2m/h$. In each copy count one loss per active row
that loses its witness. Since $2mt\le k$, the expected number of losses is at most
\[
                    2mq\cdot 4m/h\le mt/8.
\]
Fix an outcome with at most this many losses.
Choose $m$ copies with at most $t$ losses each. Assign them
distinct reserved covers. For each loss add a witness for that row from the assigned cover. The repaired copies are disjoint covers of size at most $2t\le u$. Padding them
gives a collision.

\paragraph{The number of questions.}
The discard rule therefore always applies when needed. It accounts
for at most $(h-1)q$ questions, since a queried label leaves the pool
whatever the answer. The other questions have conditional success
probability greater than $1/h$. If $Y$ counts these questions,
summing their conditional success probabilities gives
$\mathbb E Y/h\le a$. Thus the expected number of questions is
at most $ha+(h-1)q\le J/2$. Apply Markov's inequality.
\end{proof}

The family in this lemma will be chosen only after we know the cost
of describing a search. The estimate $J=O(k(q/t)^2)$ follows from
$q>u$ and $k\ge 2t$.

\newpage
\subsection{Replaying the deletions}\label{sec:replay}

A deterministic search may use the entire history of unions and
answers. Suppose it stops after $a$ positive answers, each deleting
the queried label. Fix a population of $N\ge k\ge2a$ labels,
a set $B$ of $b$ survivors and the initial hit counts on specified
rows. Rows hitting $B$ stay in the union throughout.

\begin{replaylemma}
If at most $h'$ rows miss $B$ and lack a count, the number of targets
consistent with these data and finishing in at most $J$ questions is
at most
\begin{equation}\label{eq:replay}
  \sum_{z=0}^{\min(h',a)}\binom Nz\binom J{a-z}
       \le (2N/k)^{h'}\binom{k+J}a .
\end{equation}
\end{replaylemma}
\begin{proof}
For each initially hit row missing $B$ whose count is unknown,
mark the last label deleted from that row.
Let $Z$ be the set of marked labels. Send $Z$ and the positions of
positive answers to queries about labels outside $Z$.

Let $P$ be the set of labels deleted so far. For a row with a known count,
subtract the number of its hits in $P$.
Any other row is in the union precisely if it hits $B$ or $Z\setminus P$.
Indeed a row that will disappear still contains its last witness.
This recovers the current union and hence the next question.
A query about $x\in Z$ succeeds exactly when $x\notin P$.
The transmitted positions give all other answers. We recover the
target by adding the deleted labels to $B$.

With $|Z|=z$ the two sets have at most $\binom Nz$ and
$\binom J{a-z}$ possibilities respectively. For $z\le a$, compare factors in
$\binom Nz/\binom kz\le(2N/k)^z$ using $2a\le k$, then apply Vandermonde's identity.
\end{proof}

Each mark costs $O(\log(n/k))$ bits
beyond the common binomial factor. This is too much to pay on
every row. We shall choose the population so that for at least half the targets,
every surviving half misses only rows of small total cost.

\subsection{Choosing the population}
Put $M=\floor{\log(n/k)}$ and $\lambda(c)=\floor{\log(1+c)}$.
Write $c_i(S)$ for the number of labels in $S$ hit by row $i$.
The set $I$ in the next lemma specifies the rows for which we use counts.

\begin{populationlemma}
One can choose a population $V$ of $N\ge k(n/k)^{7/8}$ labels and a
set of rows $I$ so that at least half the $t$-sets $S$ of $V$ have
the following property. For every $b$-subset $B$ of $S$, let $R$ be the
set of rows missing $B$. Then
\[
       |R\setminus I|\le80q/M,\qquad
       \sum_{i\in R\cap I}\lambda(c_i(S))\le88q .
\]
\end{populationlemma}

\begin{proof}
For $\varnothing\ne W\subseteq[n]$ put $p_i(W)=c_i(W)/|W|$.
Give row $i$ weight $w_i(W)=\min(M,\lambda(t p_i(W)))$.
Choose $V$ maximizing
\[
 \log |W|-\frac{1}{8q}\sum_{i=1}^q w_i(W).
\]
Write $N=|V|$, $p_i=p_i(V)$, $w_i=w_i(V)$. Comparison with all labels
gives $N\ge n2^{-M/8}\ge k(n/k)^{7/8}\ge2t$. Take $I=\{i:w_i<M\}$.

\newpage
If a set of rows $R$ has $\sum_{i\in R} w_i>80q$, fewer than
$N/256$ labels of $V$ belong to at most $8q/t$ of these rows.
Otherwise take those labels as $W$. Since $\lambda(c)\le c$,
$\sum_{i\in R} w_i(W)\le t\sum_{i\in R}p_i(W)\le8q$.
Since $p_i(W)\le256p_i$, every weight outside $R$ increases by at most eight. The total
weight drops by more than $64q$, while $\log |W|$ drops by at most
eight, contradicting maximality.

Draw $t$ labels uniformly without replacement from $V$ to form $S$.
Fix $b$ positions and expose only those labels in order.
Call a step bad if the unhit rows have total weight above $80q$
just before the step and it hits at most $8q/t$ new rows.
Given the previous labels, the probability of a bad step is at most $1/128$,
since at least $N/2$ labels remain.

The weight of the unhit rows can only decrease. If it ends above
$80q$, it exceeded $80q$ before every step. At most $t/8$ steps
can hit more than $8q/t$ new rows, so at least $b-t/8$ steps are bad.
Any $j$ specified steps are all bad with probability at most $2^{-7j}$.
Summing over at most $2^t$ choices of positions and $2^b$ choices
of bad steps, the probability that some $b$-subset leaves weight
above $80q$ unhit is at most
\[
 2^{t+b} 2^{-7(b-t/8)}\le 2^{-9t/8}<1/4.
\]

For $i\in I$,
\[
 \mathbb E\big[(\lambda(c_i(S))-w_i)_+\big]
 \le\mathbb E[c_i(S)/2^{w_i}]=t p_i/2^{w_i}<2 .
\]
Indeed, an excess of $j\ge1$ requires $c_i(S)\ge 2^{w_i+j}-1\ge j2^{w_i}$.
By Markov's inequality the sum of these excesses exceeds $8q$ with
probability at most $1/4$. Thus at least half the targets satisfy both bounds.
For each such $S$ and each surviving $B$, a row outside $I$
costs $M$ units of the $80q$ budget if it misses $B$. On the missed rows
in $I$ the sum of $\lambda(c_i(S))$ is at most $80q+8q$.
\end{proof}

\paragraph{Counting targets.}
Take $\mathcal G$ to be the family of good $t$-sets from the
population lemma. The search lemma applies to $\mathcal G$ itself.
At least $\binom Nt/4$ targets finish in $J=O(k(q/t)^2)$ questions.
Fix the surviving $b$-set $B$. Send the counts on rows in $I$
missing $B$, with zero on all other rows. Write $c+1$ in binary
preceded by $\lambda(c)$ zeros. The zeros tell us how many bits follow
the leading one, so we can pad the whole list to
$q+2\cdot88q=177q$ bits.

Only the missed rows of weight $M$ can now require witnesses.
There are at most $80q/M$ such rows. Since $\log(2N/k)\le M+2$,
the extra cost in~\eqref{eq:replay} is at most
$\min(q,80q/M)(M+2)\le82q$ bits. Hence
\[
 \binom Nt
   \le 4\binom Nb\,2^{177q+82q}\binom{k+J}a
   \le 2^{261q}\binom Nb\binom{k+J}a .
\]
Use $\binom Nt/\binom Nb\ge(N/(2t))^a$ and
$\binom{k+J}a\le(e(k+J)/a)^a$.
Taking logarithms and using $a\ge t/3$ gives
\[
       a\log(N/k)\le O(q)+a\log\!\left(\frac{2et(k+J)}{ak}\right).
\]
Since $k+J=O(k(q/t)^2)$ and $q\ge t$, this yields
\[
                 t\log(N/k)\le O(q+t\log(q/t))=O(q).
\]
Now $\log(N/k)\ge(7/8)\log(n/k)$ and $t=\Theta(u)$, as required.
\hfill$\square$

The formal proof gives
$\min\{D,uL(n,k)\}/2185\le Q\le24\min\{D,uL(n,k)\}$.

\newpage
\section{Applications}\label{sec:applications}
\subsection{The first success}

A row is \emph{useful} on $A$ if its Hamming weight on $A$ lies
between $1$ and $d$. A $q\times n$ binary matrix is a
\emph{$(k,d,n)$-locally thin code} of length $q$ if every set of
exactly $k$ columns has a useful row~\cite[Theorem~12]{debonis}.
See also De~Bonis~\cite{debonis-tcs}.

\begin{corollary}\label{cor:thin}
For $1\le d<k\le n$, let $v=\floor{k/(d+1)}$ and
$D=\ceil{(n-k+1)/d}$. The minimum length of a $(k,d,n)$-locally
thin code is $\Theta(\min\{D,vL(n,k)\})$. It equals $D$ if $D\le v+1$.
\end{corollary}
\begin{proof}
Choose $d+1$ positive group sizes summing to $k$ with minimum $v$.
A collision of these sizes would leave the $k$ columns without a
useful row. Theorem~\ref{thm:balanced-disjoint} gives the lower
bound, including the exact case. For the upper bound $D$, partition
$n-k+1$ labels into $D$ rows of size at most $d$.

For the other bound we prove a little more. For $d<s\le n$ we want
each $s$-set $A$ and each $W\subseteq A$ of size $\ceil{s/2}$ to
have a row useful on $A$ that hits $W$.

Hash the labels into $1024r$ buckets, one row per bucket.
For $d\ge2$ take $r=\floor{s/(d+1)}$ and $w=\ceil{s/2}$.
It suffices that $W$ occupy more than $r$ buckets, since at most
$r$ can contain more than $d$ labels of $A$.
For $d=1$ take $r=\floor{3s/4}$ and $w=s$.
If $A$ occupies $p>r$ buckets, at least $2p-s>s/2$ of them
contain just one label of $A$. Every $W$ contains such a label.

Thus it suffices to spread each $w$-set $E$ over more than $r$
buckets in some assignment. For a uniformly random map $f$,
\[
 \Pr(|f(E)|\le r)\le \binom{1024r}{r}1024^{-w}
      \le 2^{12r-10w}\le 2^{-w},
\]
since $r\le3w/4$. As $\binom nw\le(en/w)^w$ and $w\ge s/2$,
$O(L(n,s))$ independent maps suffice by the union bound.
This costs $O((s/d)L(n,s))$ rows. Take $s=k$ and use $k/d\le4v$.
\end{proof}

\subsection{Clearing the active set}

In a fixed schedule, columns are stations and rows are time slots.
Active stations with a one in the current row transmit. If between
$1$ and $d$ transmit, the slot succeeds and they leave. Otherwise
none leaves. A schedule \emph{clears} a set if no station remains
active. Schedules clearing every set of at most $k$ stations
are precisely the $\mathrm{KG}(k,d,n)$-codes of
De~Bonis~\cite[Theorem~4]{debonis}.

\begin{corollary}\label{cor:conflicts}
Let $1\le d<k\le n$. The minimum length of a fixed schedule clearing
every set of exactly $k$ stations is $\Theta((k/d)L(n,k))$. The same
estimate holds for sets of at most $k$ stations.
\end{corollary}
\begin{proof}
The first successful slot is useful on the original set, since
no station has left. For $n\ge2k$ apply Corollary~\ref{cor:thin}
and use $D\ge(n-k)/d\ge n/(2d)$ and $L(n,k)\le n/k$.
For $n<2k$ at least $\ceil{k/d}$ slots are needed.

For the upper bound use the halving argument of De~Bonis~\cite[Theorem~10]{debonis}.
Start with $s=k$. While $s>d$, run the rows constructed above for $s$.
Extend the active set at the start of the stage to an $s$-set $A$.
If at least $\ceil{s/2}$ stations survive, take that many as $W$.
A row useful on $A$ hits a survivor. Since all active stations lie
in $A$, at most $d$ transmit in that slot, so this survivor leaves.
Replace $s$ by $\floor{s/2}$ and repeat. One last slot clears the rest.
Summing the lengths gives $O((k/d)\sum_{j\ge0}2^{-j}(L(n,k)+j))
=O((k/d)L(n,k))$.
\end{proof}

\newpage
\subsection{Separating two groups}

A binary code is \emph{disjointly $r$-superimposed} if any two groups of
$1$ to $r$ labels with the same union intersect~\cite[Definition~4.1]{csuros}.
Single-user tracing requires a label common to \emph{all} such groups
for each union. Alon and Asodi~\cite{asodi} obtained rate $\Theta(1/r)$
in this case.

\begin{corollary}\label{cor:codes}
For $n\ge2$ and $1\le r\le n$, the minimum length of a
disjointly $r$-superimposed code with $n$ columns is $\Theta(rL(n,r))$.
\end{corollary}
\begin{proof}
For $n\ge4r$ apply Theorem~\ref{thm:balanced-disjoint} to two groups of size $r$.
For $4\le n<4r$ use two groups of size $\floor{n/4}=\Theta(r)$
and note that $L(n,r)\le2$. For $n=2,3$ distinct columns require at least one row.

For the upper bound take the schedule of Corollary~\ref{cor:conflicts}
with $k=\min(n,2r)$ and $d=1$. Activate two disjoint groups.
The first successful slot hits exactly one of them.
\end{proof}

\paragraph{Rates.}
In an \emph{$r$-locally thin} family, any $r$ sets have a point
in exactly one of them. For either class let $M_r(q)$ be the maximum
number of distinct columns of length $q$. The rate is
$\limsup_{q\to\infty}q^{-1}\log M_r(q)$.

\begin{corollary}\label{cor:rates}
For disjointly $r$-superimposed codes ($r\ge1$) and $r$-locally
thin families ($r\ge2$), $\log M_r(q)\ord q/r$ for all sufficiently
large $q$ depending on $r$. Both rates are of order $1/r$.
\end{corollary}
\begin{proof}
For $n\ge2r$ we have $r\log(n/r)=O(q)$ by Corollary~\ref{cor:codes}
for codes and Corollary~\ref{cor:thin} with $k=r,d=1$ for $r$-locally thin
families. Thus $\log n=O(q/r)$ for $q\ge r\log(2r)$, even if $n<2r$.

Conversely, take $n=r2^{\floor{cq/r}}$ for a small absolute $c>0$.
For large $q$ the schedule of Corollary~\ref{cor:conflicts}
with $k=2r,d=1$ fits in $q$ rows. The first success on two disjoint groups separates them.
On any $r$ labels it isolates one, and on a pair it distinguishes the columns.
\end{proof}

Cs\H{u}r\"os and Ruszink\'o~\cite[Theorem~4.3 and Problem~5.3]{csuros}
bounded the disjointly superimposed rate between $1/(2r)$ and
$(1/2+o(1))(\log r)/r$. Corollary~\ref{cor:rates} closes this
logarithmic gap.

For local thinness Alon, Fachini and K\"orner~\cite[Theorems 1 and 2]{thin}
proved $\Theta(1/r)$ for even $r$ and $O((\log r)/r)$ for odd $r$.
For $r=2s+3$, $s\ge3$, their proof starts with a collision of sizes
$s,s$ and adds three columns agreeing outside the union.
Prescribing $s+1$ and $s+2$ gives all $r$ columns at once.

\end{document}